\documentclass[a4paper,12pt]{article}
\usepackage{dsfont}
\usepackage{amsmath,comment}
\usepackage{extarrows}
\usepackage{amssymb,amsthm}
\usepackage{mathrsfs,amsfonts}
\usepackage{color}
\usepackage{graphicx}
\usepackage{bbm}
\usepackage{ulem}
\usepackage[hypertexnames=false,colorlinks=true, linkcolor=blue, urlcolor=red, citecolor=green]{hyperref}
\usepackage{chngcntr}
\counterwithin{equation}{section}

\allowdisplaybreaks

\allowdisplaybreaks

\newtheorem{con1}{Condition}[section]
\newtheorem{thm1}{Theorem}[section]
\newtheorem{def1}[thm1]{Definition}
\newtheorem{lem1}[thm1]{Lemma}
\newtheorem{cor1}[thm1]{Corollary}
\newtheorem{pro1}[thm1]{Proposition}
\newtheorem{rem1}[thm1]{Remark}
\newtheorem{ass1}[thm1]{Assumption}
\newtheorem{exa1}{\it{Example}}[section]

\def\benumerate{\begin{enumerate}}\def\eenumerate{\end{enumerate}}
\def\bitemize{\begin{itemize}}\def\eitemize{\end{itemize}}

\def\beqlb{\begin{eqnarray}}\def\eeqlb{\end{eqnarray}}
\def\beqnn{\begin{eqnarray*}}\def\eeqnn{\end{eqnarray*}}

\def\eqref#1{{\rm(\ref{#1})}}

\def\ar{\!\!\!&}

\def\proof{\noindent{\it Proof.~}}
\def\qed{\hfill$\square$\smallskip}

\def\mbb{\mathbf}
\def\mbb{\mathbb}

\newcommand{\R}{\mathbb R}

\title{Harnack inequalities for multidimensional SDEs driven by
       \(\alpha\)-stable processes}

\author{Shukai Chen\thanks{
School of Mathematics and Statistics \& Key Laboratory of Analytical
Mathematics and Applications (Ministry of Education) \& Fujian Provincial
Key Laboratory of Statistics and Artificial Intelligence, Fujian Normal
University, 350117 Fuzhou, P.R. China.
E-mail: \texttt{skchen@fjnu.edu.cn}}
\quad
Jian Wang\thanks{
School of Mathematics and Statistics \& Key Laboratory of Analytical
Mathematics and Applications (Ministry of Education) \& Fujian Provincial
Key Laboratory of Statistics and Artificial Intelligence, Fujian Normal
University, 350117 Fuzhou, P.R. China.
E-mail: \texttt{jianwang@fjnu.edu.cn}}
}

\date{}

\begin{document}
\maketitle

\begin{abstract}
Coupling by change of
 measures is a standard tool
  to establish Harnack inequalities for diffusion
  processes, but its extension to nonlinear pure-jump systems has remained a challenging
  long-standing
  open problem.
  In this paper, we establish Harnack inequalities for multidimensional SDEs with general one-sided monotone drifts driven by rotationally invariant symmetric $\alpha$-stable processes. Our approach is based on a single-jump transformation that selects, and shifts one jump in the Poisson configuration through a Mecke-type change of
  measures. This method provides a new coupling framework for nonlinear jump-driven SDEs and can be adapted to more general pure-jump systems. As applications, we derive an entropy--transportation inequality and establish
  the ultracontractivity for the associated Markov semigroups.
\end{abstract}



\date{}

\section{Introduction}

\subsection{Background}
The Harnack inequality, originating from the classical work of Harnack \cite{Harnack1887} on harmonic functions, states that for any positive harmonic function on a domain, the ratio between its supremum and infimum on any compact subset is bounded by a constant depending only on the domain and the compact subset. This fundamental regularity estimate has been extensively extended to elliptic and parabolic partial differential equations (PDEs) in \cite{Moser1961,Serrin1956}, and has become a cornerstone in the analysis of regularity, heat kernel bounds and long-time behavior of differential operators.

In the probabilistic setting, Harnack inequalities for Markov semigroups correspond to regularity properties of the underlying stochastic processes. For diffusion processes driven by Brownian motion, the theory of Harnack inequalities has been fully developed. A breakthrough was made by F.-Y. Wang \cite{Wang97}, who established the dimension-free Harnack inequality for the heat semigroup on Riemannian manifolds with curvature bounded below. To derive the
same type of inequality on manifolds with unbounded below curvature, the coupling
by change of measures was introduced in \cite{W2}. Then it was applied to the study of
Harnack-type inequalities and derivative formulas for solutions of various stochastic
equations. For example, the dimension-free Harnack inequality for stochastic differential equations (SDEs) with multiplicative noise on Riemannian manifolds via the coupling by change of measure method
was obtained in \cite{wang2011harnack}. The core idea of this method is to construct a coupling of two diffusion processes starting from different initial points by adding a suitable drift perturbation to one process, and then control the Radon--Nikodym derivative of the corresponding measure change via Girsanov's theorem. This coupling framework has been widely applied to various diffusion models, including stochastic porous media equations, functional SDEs and McKean--Vlasov systems, and has become a standard tool in stochastic analysis. We refer to \cite{WangMonograph2013} for a systematic
account of this method and its applications.

The classical coupling method for diffusions relies on drift perturbation and Girsanov's theorem. This strategy fails for jump processes for two reasons:
(i) A drift perturbation cannot compensate for the trajectory discrepancy caused by jumps, since jumps cause discontinuous changes in the path that cannot be eliminated by continuous drift adjustment.
(ii) Girsanov-type transformations for jump processes usually require modifying the jump intensity or the jump measure
(see \cite[Theorem 1.33]{OksendalSulem2005}), which is substantially more involved than in the diffusion case, and often leads to intractable Radon--Nikodym derivatives.
This difficulty has been emphasized in the literature; see, for example, \cite{DengSchilling2017,OuyangMichaelWang2012,WangSAA2014,WangZhang2015}.

It is worth noting that Harnack inequalities have been established for several classes of jump processes.
For linear and Ornstein--Uhlenbeck-type processes, see \cite{OuyangMichaelWang2012,WangBernoulli2011,WangSAA2014,JWang2011}, where the linear structure allows one to exploit coupling, transition density estimates, or semigroup transformations. For SDEs driven by subordinate Brownian motions, see \cite{Deng2014,WangWang2014}, where the time-change representation of the noise plays a central role. For additive anisotropic subordinated Brownian motions, including cylindrical $\alpha$-stable processes, see \cite{WangZhang2015}, where the coupling argument relies on the special structure of the noise. These approaches, however, do not readily extend to nonlinear SDEs driven by
pure-jump L\'evy processes, where neither a linear structure nor a useful subordination representation is available.

Therefore, new coupling mechanisms are needed.
In this paper, we will develop a coupling strategy based on a single-jump transformation. Through a Mecke-type change of measure, we select a jump and adjust its magnitude to couple two solution trajectories starting from different initial points within a finite time, while preserving the marginal distribution of the modified process and deriving an explicit Radon--Nikodym derivative.

Although the Mecke formula for Poisson random measures has been recognized as a potential alternative to Girsanov's theorem in the jump setting, its application was previously restricted to linear SDEs;
see \cite{WangBernoulli2011}.
 It remains an open problem how to construct an effective coupling for SDEs with general nonlinear drift via Mecke-type measure transformations, and to further establish explicit Harnack inequalities.
To highlight the novelty of our approach while avoiding excessive technical details, we focus in this paper on the case where the driving noise is a rotationally invariant symmetric $\alpha$-stable process.

The significance of the present work is twofold. First, our approach provides a new coupling framework for nonlinear jump SDEs. Unlike existing methods that modify the entire jump intensity, it shifts only a single jump, leading to an explicit and quantitatively controlled Radon--Nikodym derivative and more tractable estimates. The method applies to SDEs with general one-sided monotone drifts, extending beyond the linear or Lipschitz settings commonly treated by existing coupling approaches. It
 could be adapted to other L\'evy-driven SDEs and more general jump models. Second, our results sharpen the existing theory even in linear settings; see Remark \ref{e:REM} for details. The resulting
 Harnack inequalities also yield an entropy--transportation inequality and
the ultracontractivity for the associated Markov semigroups; see Section \ref{section4}.

\subsection{Main results}
Let \(d\in\mbb N\) and $\alpha\in (0,2)$. Let \(L^\alpha:=(L^\alpha_t)_{t\ge0}\) be a
(rotationally invariant) symmetric \(\alpha\)-stable process in
\(\mbb R^d\). Consider the following SDE
\begin{equation}\label{SDE}
X_t^x = x + \int_0^t b(X_{s}^x)\,ds + L^\alpha_t,
\quad t \ge 0,\,\, x\in\mbb R^d,
\end{equation}
where  there is a constant \(K\in\mbb R\) such that for all \(x,y\in\mbb R^d\),
\begin{equation}\label{ass of b}
\langle b(x)-b(y),x-y\rangle \le K |x-y|^2.
\end{equation}
It is well known
(see \cite[Theorem 2.1]{Bao} or \cite[Theorem 2]{GK80})
that there exists a strong solution to the SDE \eqref{SDE}, which is denoted by $X^x:=(X_t^x)_{t\ge0}$.

Write
\(P_tf(x)=\mbb Ef(X^x_t)\) for the associated Markov semigroup.
Throughout the paper, $C_{d,\alpha}$
(resp.\ $C_{d,\alpha,p}$)
denotes a positive constant
depending
on $d$ and $\alpha$
(resp.\ on $d$, $\alpha$ and $p$),
 which may change from line to line.

\begin{thm1}\label{main result} For any $r, t>0$, define
$$
\chi(r,t)=\begin{cases}\left(\frac{\alpha K }{1-e^{-\alpha Kt}}\right)^{1/\alpha} r,&\quad K\neq 0,\\
t^{-1/\alpha}r,&\quad K=0.\end{cases}$$
Then, the following statements hold.
\begin{itemize}
\item[{\rm(1)}] There exists a constant \(C_{d,\alpha}>0\) such that for every
\(t>0\), \(x,y\in\mbb R^d\), and
measurable function \(f\ge1\),
\[
P_t\log f(y)\le\log P_tf(x)+C_{d,\alpha}\displaystyle
\begin{cases}
\chi^2(|x-y|,t),&\quad
\chi(|x-y|,t)\le 1,\\
\log\left(1+
\chi(|x-y|,t)\right),&\quad
\chi(|x-y|,t)>1.
\end{cases}
\]

\item[{\rm(2)}] For any $p>1$, there is a constant $C_{d,\alpha,p}>0$ such that for every \(t>0\), \(x,y\in\mbb R^d\) and
measurable function
\(f\ge0\),
\[
(P_tf(y))^p\le P_tf^p(x)
\begin{cases}
 1+
C_{d,\alpha, p}
\chi^2(|x-y|,t),
&\quad
\chi(|x-y|,t)\le1,\cr
C_{d,\alpha,p}
(1+
\chi(|x-y|,t))^{d+\alpha},
&\quad
\chi(|x-y|,t)>1,
\end{cases}
\] where $C_{d,\alpha,p}$ satisfies $\lim_{p\to 1} C_{d,\alpha,p}=\infty.$
\end{itemize}
\end{thm1}

\begin{rem1}\label{e:REM}\rm
Theorem \ref{main result} is significant in the following aspects:
\begin{enumerate}
  \item[(i)] The scaling function $
  \chi(r,t)$ naturally characterizes the interplay between the drift term and the symmetric $\alpha$-stable noise. Its form is consistent with the classical diffusion scaling in the limit $\alpha\to2$; see \cite[p.~5]{WangMonograph2013}.

    \item[(ii)] For multidimensional SDEs with general monotone drift driven by symmetric
$\alpha$-stable processes, the logarithmic Harnack inequality and the
$p$-Harnack inequality established in Theorem \ref{main result} appear for the first time in the literature.
In particular,
when  $K=0$,
Theorem \ref{main result} implies that, for any $t>0$, $x,y\in\mbb R^d$ and any nonnegative measurable function $f\ge 1$,
    \begin{equation}\label{e:ine1}
    P_t\log f(y)\le\log P_tf(x)+C_{d,\alpha} \left(\frac{|x-y|}{(t\wedge1)^{1/\alpha}}\right)^2
    \end{equation}
    and
    \begin{equation}\label{e:ine2}
    (P_tf(y))^p\le P_tf^p(x)\exp\left[C_{d,\alpha,p} \left(\frac{|x-y|}{(t\wedge1)^{1/\alpha}}\right)^2\right],\quad p>1,
    \end{equation}
    respectively.
    As far as we know, \eqref{e:ine1} and \eqref{e:ine2} are the best
    previously known results.
    Both inequalities were first
    obtained in \cite[Corollary 2.2]{WangWang2014}; note that \eqref{e:ine2} was originally proved only for the
      case of $\alpha\in (1,2)$ in \cite{WangWang2014}. It is clear that Theorem
      \ref{main result} greatly improves \eqref{e:ine1} and \eqref{e:ine2}.

    \item[(iii)] The logarithmic Harnack inequality in Theorem \ref{main result}(1) is novel even in the setting of Ornstein--Uhlenbeck-type processes.
    By contrast, the $p$-Harnack inequality for Ornstein--Uhlenbeck-type processes was already established in \cite[Corollary 1.3]{JWang2011}, but with a bound of the form $(1+
    \chi(|x-y|,t))^{(d+\alpha)p}$ instead of the tighter one $(1+
    \chi(|x-y|,t))^{(d+\alpha)}$ derived here.
\end{enumerate}

\end{rem1}
\subsection{Outline of the Proof}

The main technical innovation of Theorem \ref{main result} is a single-jump transformation coupling strategy based on the Mecke formula,
which provides an alternative to the drift perturbation coupling used in the diffusion setting.
Rather than introducing
a drift perturbation, we select one suitable jump from the Poisson random measure and shift its size, so that the distance between two solution trajectories starting from $x$ and $y$ is eliminated at the selected jump time. This single-jump modification is realized through a Mecke-type change of measure, which preserves the marginal distribution of the modified process while producing an explicit Radon--Nikodym derivative.
This allows us to construct a coupling for the jump SDE that achieves coalescence at a finite jump time,
which is the key to deriving Harnack inequalities.

Below we explain the outline of the proof of Theorem \ref{main result}, which consists of three main steps:
\begin{itemize}
\item[{\rm(1)}]
Fix a time $t$. We first introduce a weighted jump sum $W_t(N)$ associated with the Poisson random measure and show, by a scaling transformation, that its distribution is independent of $t$. We then derive negative moment estimates for $W_t(N)$ from the asymptotic behavior of its Laplace transform. See Proposition \ref{prop:2.2}.  These estimates play a crucial role in controlling the Radon--Nikodym derivative.

\item[{\rm(2)}]
We next construct a probability measure $\mbb M$ on the space of Poisson point measures equipped with a distinguished atom, where the atom is selected with probability proportional to a jump weight corresponding to $W_t(N)$. Using the Mecke formula, we express this measure in terms of the original Poisson random measure and show that the corresponding single-jump shift transformation preserves the Poisson law. We then derive estimates for the relative entropy and moments of the Radon--Nikodym derivative. See Proposition \ref{le:2.7}.

\item[{\rm(3)}]
At the selected jump time, the jump is shifted by the current displacement, which makes the two trajectories meet exactly. They therefore evolve together thereafter.
Combining this coupling property with the entropy/moment estimates of the Radon--Nikodym derivative, we apply Young's inequality to obtain the logarithmic Harnack inequality, and H\"{o}lder's inequality to obtain the Harnack inequality with power.
\end{itemize}

The remainder of the paper is organized as follows. In the next section, we establish several key estimates needed for our proof. These include negative moment estimates for a weighted jump sum \(W_t(N)\) associated with the Poisson random measure, as well as explicit upper bounds for the relative entropy and the \(\Phi\)-divergence of shifted symmetric \(\alpha\)-stable distributions. In Section \ref{section2}, we show that a single-jump shift transformation preserves the Poisson law by virtue of the Mecke formula. We also derive estimates for the relative entropy and moments of the corresponding Radon-Nikodym derivative. The final section contains the proof of Theorem \ref{main result}, together with some applications of this theorem, including the entropy--transportation inequality and the ultracontractivity for the associated semigroups.

\section{Some Key Estimates}
Let \(N(ds,dz)\) be the Poisson jump measure of the symmetric $\alpha$-stable process \(L^\alpha\). Its
intensity is given by
\begin{equation}\label{levy measure}
ds\nu_{d,\alpha}(dz),\quad
\nu_{d,\alpha}(dz)=c_{d,\alpha}|z|^{-d-\alpha}dz,
\end{equation}
where \(c_{d,\alpha}>0\).
We write \(\mbb P\) for the law of the Poisson random measure \(N(ds,dz)\), and \(\mbb E\) for the corresponding expectation under \(\mbb P\).

Fix \(t>0\).  Define
\begin{equation}\label{def g and A}
g_t(s,z)=\frac{|z|^{d+\alpha}}{a_t(s)^{d+\alpha}+|z|^{d+\alpha}},\,\,
A_t(s,z)=\frac{c_{d,\alpha}}{a_t(s)^{d+\alpha}+|z|^{d+\alpha}},
\quad 0\le s\le t,\, \,z\in\mbb R^d,
\end{equation}
where
\[
a_t(s)=e^{Ks}\left(\int_0^t e^{-\alpha Kr}\,dr\right)^{1/\alpha}.
\]

In particular, $g_t(s,z)\,ds\,\nu_{d,\alpha}(dz)=A_t(s,z)\,ds\,dz$ and $\int_0^t a_t(s)^{-\alpha}\,ds=1$.

We have the following simple estimate.

\begin{lem1}\label{le:2.1}
For every \(0\le s\le t,\)
\begin{equation}\label{eq:5}
\int_{\mbb R^d} g_t(s,z)\,\nu_{d,\alpha}(dz)
=c_{d,\alpha}J_{d,\alpha}a_t(s)^{-\alpha},
\end{equation}
where
\begin{equation}\label{eq:J-dimensional}
J_{d,\alpha}=\frac{\omega_{d-1}\pi}{d+\alpha}
\csc\left(\frac{\pi d}{d+\alpha}\right),\quad \omega_{d-1}=\frac{2\pi^{d/2}}{\Gamma(d/2)}.
\end{equation}
\end{lem1}
\proof Note that
\[
\int_{\mbb R^d}g_t(s,z)\,\nu_{d,\alpha}(dz)
=c_{d,\alpha}\int_{\mbb R^d}
\frac{dz}{a_t(s)^{d+\alpha}+|z|^{d+\alpha}}.
\]
By a change of variables
$u=z/a_t(s)$
and polar coordinates, we have
\begin{align*}
\int_{\mbb R^d}
\frac{dz}{a_t(s)^{d+\alpha}+|z|^{d+\alpha}}&=a_t(s)^{-\alpha}\int_{\mbb R^d}
\frac{du}{1+|u|^{d+\alpha}}\\
&=a_t(s)^{-\alpha}\int_{\mbb S^{d-1}}d\sigma \int_0^\infty \frac{r^{d-1}}{1+r^{d+\alpha}}\,d r\\
&=a_t(s)^{-\alpha}\omega_{d-1}\int_0^\infty \frac{r^{d-1}}{1+r^{d+\alpha}}\,d r\\
&=a_t(s)^{-\alpha}J_{d,\alpha},
\end{align*}
where $\sigma$ is the surface measure on $\mbb S^{d-1}$ with $\sigma(\mbb S^{d-1})=\omega_{d-1}$, and
\[
J_{d,\alpha}:=\omega_{d-1}\int_0^\infty
\frac{r^{d-1}}{1+r^{d+\alpha}}\,dr
=\frac{\omega_{d-1}\pi}{d+\alpha}
\csc\left(\frac{\pi d}{d+\alpha}\right);
\] see \cite[3.241.2; p.\ 322]{Gra07}.
This proves the result. \qed

Define a weighted jump sum
\begin{equation}\label{e:WN}
W_t(N)=\int_0^t\int_{\mbb R^d}g_t(s,z) N(ds,dz).
\end{equation}
Then, \eqref{eq:5} implies that, for any $t>0$,  $$\mbb E W_t(N)=c_{d,\alpha} J_{d,\alpha} \int_0^t a_t(s)^{-\alpha}\,ds=c_{d,\alpha} J_{d,\alpha}<\infty.$$
In particular, $\mbb E W_t(N)$ is independent of $t$.
Furthermore, we have the following negative moment estimates for $W_t(N)$.

\begin{pro1}\label{prop:2.2} For any $t>0$,
\(W_t(N)\) and \({\mathcal W(N)}\) have the same law, where
\begin{equation}\label{W_alpha}
{\mathcal W(N)}
=\int_0^1\int_{\mbb R^d}
\frac{|u|^{d+\alpha}}{1+|u|^{d+\alpha}}\,N(ds,du).
\end{equation}
Moreover, $W_t(N)>0$ almost surely, and there are constants $C_1, C_2>0$ $($ depending on $d$ and $\alpha$ only $)$ such that, for every \(\theta>0\) and $t>0$,
\begin{equation}\label{finite moment}
\mbb E\left[W_t(N)^{-\theta}\right]
=\mbb E\left[ \mathcal W(N) ^{-\theta}\right]
\leq
\frac{ C_1\Gamma(\theta/\beta)}
{\beta\Gamma(\theta)}
 C_2 ^{-\theta/\beta},
\end{equation}
where \(\beta=\alpha/(d+\alpha)\).
\end{pro1}
\proof Define
\[
\rho_t(s)=\left(\int_0^te^{-\alpha Ku}\,du\right)^{-1}
\int_0^s e^{-\alpha Ku}\,du,\quad 0\le s\le t.
\]
Consider the transformation
\[
(s,z)\mapsto (r,u),\quad r=\rho_t(s),\,\, u=\frac{z}{a_t(s)}.
\]
Since \(a_t(s)>0\), the transformation sends \([0,t]\times\mbb R^d\) onto
\([0,1]\times\mbb R^d\). On the other hand, by the definition of $a_t(s)$,
\[
a_t(s)^{-\alpha}
=
\left(\int_0^te^{-\alpha Ku}\,du\right)^{-1}e^{-\alpha Ks}=\rho'_t(s)=dr/ds,
\]
Thus, under the transformation above, the intensity
measure of \(N(ds,dz)\) satisfies
\[
ds\,\nu_{d,\alpha}(dz)
=ds\,c_{d,\alpha}|a_t(s)u|^{-d-\alpha}a_t(s)^d\,du
=ds\,c_{d,\alpha}a_t(s)^{-\alpha}|u|^{-d-\alpha}\,du=c_{d,\alpha}\,d r|u|^{-d-\alpha}du.
\]
In particular, the density function of the Poisson measure \(N(ds,dz)\)
is invariant under this transformation.

Note that, for all $s>0$,
\[
g_t(s,a_t(s)u)
=
\frac{|a_t(s)u|^{d+\alpha}}
{a_t(s)^{d+\alpha}+|a_t(s)u|^{d+\alpha}}
=
\frac{|u|^{d+\alpha}}
{1+|u|^{d+\alpha}}.
\]
Then
\[
W_t(N)=
\int_0^t\int_{\mbb R^d}g_t(s,z)N(ds,dz)\stackrel{d}{=}
\int_0^1\int_{\mbb R^d}
\frac{|u|^{d+\alpha}}
{1+|u|^{d+\alpha}}
\,N(dr,du)=\mathcal W(N).
\]
The right-hand side is precisely the random variable \({\mathcal W(N)}\) defined by \eqref{W_alpha}.

The Laplace transform of \(\mathcal W(N)\) is
\begin{align}\label{laplace of Wa}
 \mbb E(e^{-r\mathcal W(N)})
&=\exp\left\{
-\int_0^1\int_{\mbb R^d}
\left(1-\exp\left(-r\frac{|z|^{d+\alpha}}{1+|z|^{d+\alpha}}\right)\right)
c_{d,\alpha}|z|^{-d-\alpha}dz\,ds
\right\}\cr
&=\exp(-c_{d,\alpha}I(r)),
\end{align}
where
\[
I(r):=\int_{\mbb R^d}
\left(1-\exp\left(-r\frac{|z|^{d+\alpha}}{1+|z|^{d+\alpha}}\right)\right)
|z|^{-d-\alpha}dz.
\]
Using polar coordinates, we obtain that for $r\ge1$,
\begin{align*}
I(r)&=\omega_{d-1}\int_0^\infty\left(1-\exp\left(-r\frac{\rho^{d+\alpha}}
{1+\rho^{d+\alpha}}\right)\right)
\rho^{-\alpha-1}d\rho\\
&\geq\omega_{d-1}\int_0^1
\left(1-\exp\left(-\frac{r\rho^{d+\alpha}}{2}\right)\right)
\rho^{-1-\alpha}d\rho\\
&=\frac{\omega_{d-1}}{d+\alpha}\left(\frac r2\right)^\beta
\int_0^{r/2}(1-e^{-u})u^{-1-\beta}du\\
&
\ge \frac{\omega_{d-1}}{d+\alpha}\left(\frac r2\right)^\beta
\int_0^{1/2}(1-e^{-u})u^{-1-\beta}du=:C_{d,\alpha} r^\beta,
\end{align*}
where \(\beta=\alpha/(d+\alpha)\). Here, in the inequality above we used $\rho^{d+\alpha}/(1+\rho^{d+\alpha})\ge \rho^{d+\alpha}/2$
for \(0<\rho\le1\), and the
second equality follows from a change of variables \(u=r\rho^{d+\alpha}/2\).
Then, \eqref{laplace of Wa} implies that there exists
\(C_{d,\alpha}>0\) such that for \(r\ge 1\),
\begin{equation}\label{laplace of Wa2}
\mbb E(e^{-r\mathcal W(N)}) = \exp(-c_{d,\alpha} I(r)) \le \exp(-C_{d,\alpha} r^\beta).
\end{equation} In particular, letting $r\to \infty$ in \eqref{laplace of Wa2}, we know that $\mbb P(\mathcal W(N)=0)=0.$

By the identity
\[
x^{-\theta}=\frac{1}{\Gamma(\theta)}\int_0^\infty r^{\theta-1}e^{-rx}\,dr,\quad x>0,
\]
we have
$$
\mbb E( \mathcal W(N) ^{-\theta})
=\frac{1}{\Gamma(\theta)}
\int_0^\infty
 r^{\theta-1}\mbb E\left(e^{-r\mathcal W(N)}\right)\,dr.
$$
Note that, by \eqref{laplace of Wa2}, we can get that there are constants $C_1, C_2>0$ (depending on $d$ and $\alpha$ only) such that for all $r>0$,
$$\mbb E(e^{-r\mathcal W(N)}) \le C_1\exp(-C_2 r^\beta).$$
Consequently,
\[
\begin{aligned}
\mbb E(\mathcal W(N)^{-\theta})
&= \frac{1}{\Gamma(\theta)}
\int_0^\infty r^{\theta-1}\mbb E(e^{-r\mathcal W(N)})\,dr \\
&\le \frac{C_1}{\Gamma(\theta)}
\int_0^\infty r^{\theta-1} e^{-C_2 r^\beta}\,dr
=
\frac{C_1\Gamma(\theta/\beta)}{\beta\,\Gamma(\theta)}
C_2^{-\theta/\beta},
\end{aligned}
\]
thanks to the definition of the Gamma function.
The proof is complete.\qed

Define
\begin{equation}\label{J and pi}
\pi_{d,\alpha}(v)=\frac{1}{J_{d,\alpha}(1+|v|^{d+\alpha})},
\quad v\in\mbb R^d,
\end{equation} where \(J_{d,\alpha}\) is given in \eqref{eq:J-dimensional}. In particular, $\pi_{d,\alpha}(v)$ is a probability density function.
For \(z\in\mbb R^d\) and \(\theta>0\), define
\begin{equation}\label{D and Phi}
\begin{aligned}
D_{d,\alpha}(z)
&=\int_{\mbb R^d}\pi_{d,\alpha}(v)
\log\frac{\pi_{d,\alpha}(v)}{\pi_{d,\alpha}(v+z)}dv,\\
\Phi_{d,\alpha,\theta}(z)
&=\int_{\mbb R^d}\pi_{d,\alpha}(v)
\left(\frac{\pi_{d,\alpha}(v)}{\pi_{d,\alpha}(v+z)}\right)^\theta dv.
\end{aligned}
\end{equation}

It is clear that $D_{d,\alpha}(z)$ is the relative entropy (also called the Kullback-Leibler divergence) between $\pi_{d,\alpha}(v)\,dv$ and $\pi_{d,\alpha}(v+z)\,dv$. On the other hand, according to \eqref{e:make--} below, $\Phi_{d,\alpha,\theta}(z)$ is the $\Phi$-divergence between $\pi_{d,\alpha}(v)\,dv$ and $\pi_{d,\alpha}(v+z)\,dv$ with $\Phi(r)=r^{\theta+1}$; see \cite{Cha}.

\begin{lem1}\label{le:2.4} The following statements hold.

\begin{itemize}
\item[{\rm(1)}]
There is a constant \(C_{d,\alpha}>0\) such that, for every
\(z\in\mbb R^d\),
\[
D_{d,\alpha}(z)\le C_{d,\alpha}
\min\left\{\log(1+|z|),|z|^2\right\}.
\]
\item[{\rm(2)}] There is a constant \(C_{d,\alpha}>0\) such that
for all  $z\in \R^d$ and \(\theta>0\),
$$\Phi_{d,\alpha,\theta}(z)\le \min\left\{(1+|z|)^{(d+\alpha)\theta}, 1+C_{d,\alpha}\theta(\theta+1)|z|^2(1+|z|)^{(d+\alpha)(1+|\theta-1|)}\right\}.$$
\end{itemize}
\end{lem1}

\proof (1) We first estimate \(D_{d,\alpha}(z)\). Since \(\pi_{d,\alpha}(v)\) is even, taking \(v=-u\), we have for all $z\in\mbb R^d$,
\[
\begin{aligned}
D_{d,\alpha}(-z)
&=\int_{\mbb R^d}\pi_{d,\alpha}(v)
  \log\frac{\pi_{d,\alpha}(v)}{\pi_{d,\alpha}(v-z)}\,dv\cr
&=\int_{\mbb R^d}\pi_{d,\alpha}(-u)
  \log\frac{\pi_{d,\alpha}(-u)}{\pi_{d,\alpha}(-u-z)}\,du\cr
&=\int_{\mbb R^d}\pi_{d,\alpha}(u)
  \log\frac{\pi_{d,\alpha}(u)}{\pi_{d,\alpha}(u+z)}\,du=D_{d,\alpha}(z),
\end{aligned}
\] and so, by a change of variables again,
\begin{align*}D_{d,\alpha}(z)=&\int_{\mbb R^d}\pi_{d,\alpha}(v-z)
  \log\frac{\pi_{d,\alpha}(v-z)}{\pi_{d,\alpha}(v)}\,dv=\int_{\mbb R^d}\pi_{d,\alpha}(v+z)
  \log\frac{\pi_{d,\alpha}(v+z)}{\pi_{d,\alpha}(v)}\,dv\\
  =&-\int_{\mbb R^d}\pi_{d,\alpha}(v+z)
  \log\frac{\pi_{d,\alpha}(v)}{\pi_{d,\alpha}(v+z)}\,dv .
\end{align*}
Thus,
$$
D_{d,\alpha}(z)=\frac{1}{2}\int_{\mbb R^d} (\pi_{d,\alpha}(v+z)-\pi_{d,\alpha}(v))(\log \pi_{d,\alpha}(v+z)-\log \pi_{d,\alpha}(v))\,dv.
$$

By Jensen's inequality
and the fact that $d+\alpha>1$, we have
\[
\left(\frac{|v|+|z|}{1+|z|}\right)^{d+\alpha}
\le |v|^{d+\alpha}\frac{1}{1+|z|}+\frac{|z|}{1+|z|},\quad v,z\in \mbb R^d,
\]
and so
\[
1+|v+z|^{d+\alpha}\le 1+\left(|v|+|z|\right)^{d+\alpha}
\le 1+\left(1+|z|\right)^{d+\alpha-1}\left(|v|^{d+\alpha}+|z|\right).
\]
Since, for all $z,v\in \mbb R^d$,
\[
\begin{aligned}
&\left(1+|z|\right)^{d+\alpha}\left(1+|v|^{d+\alpha}\right)
-\left(1+(1+|z|)^{d+\alpha-1}\left(|v|^{d+\alpha}+|z|\right)\right)\cr
&=\left(1+|z|\right)^{d+\alpha-1}\left(1+|z||v|^{d+\alpha}\right)-1\ge0,
\end{aligned}
\] it holds that
\begin{equation}\label{e:aaa}
\frac{\pi_{d,\alpha}(v)}{\pi_{d,\alpha}(v+z)}
=\frac{1+|v+z|^{d+\alpha}}{1+|v|^{d+\alpha}}
\le
(1+|z|)^{d+\alpha}.
\end{equation}
Therefore,
\begin{align*}D_{d,\alpha}(z)&\le C_{d,\alpha}
\log(1+|z|)\int_{\mbb R^d} (\pi_{d,\alpha}(v+z)+\pi_{d,\alpha}(v))\,dv\le C_{d,\alpha}
\log(1+|z|).\end{align*}

On the other hand, note that
$$\nabla \pi_{d,\alpha}(v)=-\frac{(d+\alpha)|v|^{d+\alpha-2} v}{J_{d,\alpha} (1+|v|^{d+\alpha})^2},\quad v\neq 0.
$$
For any $z\in \mbb R^d$ with $|z|\le 1/4$, by \eqref{e:aaa} and the mean value theorem, we can get that
\begin{align*}
D_{d,\alpha}(z)&= \frac{1}{2}\int_{\{|v|\le 2|z|\}} (\pi_{d,\alpha}(v+z)-\pi_{d,\alpha}(v))(\log \pi_{d,\alpha}(v+z)-\log \pi_{d,\alpha}(v))\,dv\\
&\quad+\frac{1}{2}\int_{\{|v|\ge 2|z|\}} (\pi_{d,\alpha}(v+z)-\pi_{d,\alpha}(v))(\log \pi_{d,\alpha}(v+z)-\log \pi_{d,\alpha}(v))\,dv\\
&\le \left(C_{d,\alpha}\int_{\{|v|\le 1/2\}}\,d v+C_{d,\alpha}\int_{\{|v|\ge 2|z|\}} \frac{1}{(1+|v|)^{d+\alpha+2}}\,dv\right)|z|^2\\
&\le C_{d,\alpha}|z|^2.
\end{align*}

Combining the two estimates, we obtain that for all $z\in \mbb R^d$,
\begin{align*}D_{d,\alpha}(z)\le & \begin{cases} C_{d,\alpha} |z|^2,&\quad |z|\le 1/4,\\
C_{d,\alpha} \log(1+|z|),&\quad |z|\ge 1/4\end{cases}\\
\le & C_{d,\alpha} \min\{ |z|^2, \log(1+|z|)\},\end{align*} which proves the assertion for $D_{d,\alpha}(z)$.

(2) We now turn to the estimate of \(\Phi_{d,\alpha,\theta}(z)\).
Since \(\pi_{d,\alpha}(v)\) is a probability density, we can get from \eqref{e:aaa} that
\begin{equation}\label{e:proof1}
\Phi_{d,\alpha,\theta}(z)
\le(1+|z|)^{(d+\alpha)\theta},\quad z\in\mbb R^d.
\end{equation}

On the other hand, by a change of variables $v=u-z$, we find that
\begin{align*}
\Phi_{d,\alpha,\theta}(z)&
=\int_{\mbb R^d}\pi_{d,\alpha}(v)\left(\frac{\pi_{d,\alpha}(v)}{\pi_{d,\alpha}(v+z)}\right)^\theta dv=\int_{\mbb R^d}\pi_{d,\alpha}(v+z)\left(\frac{\pi_{d,\alpha}(v)}{\pi_{d,\alpha}(v+z)}\right)^{\theta+1} dv\\
&=\int_{\mbb R^d}\pi_{d,\alpha}(u)\left(\frac{\pi_{d,\alpha}(u-z)}{\pi_{d,\alpha}(u)}\right)^{\theta+1} du.\end{align*}
Furthermore, by the fact that $\pi_{d,\alpha}(x)$ is an even function on $\mbb R^d$,
\begin{align}\label{e:make--}\Phi_{d,\alpha,\theta}(z)=&\int_{\mbb R^d}\pi_{d,\alpha}(-u)\left(\frac{\pi_{d,\alpha}(-u-z)}{\pi_{d,\alpha}(-u)}\right)^{\theta+1} du=\int_{\mbb R^d}\pi_{d,\alpha}(u)\left(\frac{\pi_{d,\alpha}(u+z)}{\pi_{d,\alpha}(u)}\right)^{\theta+1} du.\end{align}

By the mean value theorem, we know that
$$ r^{\theta+1}\le 1+(\theta+1)(r-1)+\frac{\theta(\theta+1)}{2}(r-1)^2\begin{cases} (r\wedge1)^{\theta-1},&\quad \theta\in (0,1],\\
 (r\vee1)^{\theta-1},&\quad \theta\in [1,\infty).\end{cases}.$$
Then, for all $z\in \mbb R^d$,
\begin{align*}\Phi_{d,\alpha,\theta}(z)&\le 1+ (\theta
+
1)\int_{\mbb R^d} \pi_{d,\alpha}(u)\left(\frac{\pi_{d,\alpha}(u+z)}{\pi_{d,\alpha}(u)} -1\right)\,du\\
&\quad +\frac{\theta(\theta+1)}{2}(1+|z|)^{(d+\alpha)|\theta-1|}\int_{\mbb R^d} \pi_{d,\alpha}(u) \left( \frac{\pi_{d,\alpha}(u+z)}{\pi_{d,\alpha}(u)} -1\right)^2  du\\
&=1+\frac{\theta(\theta+1)}{2}(1+|z|)^{(d+\alpha)|\theta-1|}\int_{\mbb R^d} \pi_{d,\alpha}(u) \left( \frac{\pi_{d,\alpha}(u+z)}{\pi_{d,\alpha}(u)} -1\right)^2  du,\end{align*}
where the inequality above follows from the fact that
$$C_{d,\alpha} (1+|z|)^{-d-\alpha}\le \frac{\pi_{d,\alpha}(u+z)}{\pi_{d,\alpha}(u)}\le (1+|z|)^{d+\alpha},\quad z,u\in \mbb R^d$$ (thanks to \eqref{e:aaa}), and in the equality above we used the fact that $\pi_{d,\alpha}(v)$ is a probability density. Furthermore, for $z\in \mbb R^d$,
\begin{align*}
\int_{\mbb R^d}\pi_{d,\alpha}(u)\left(\frac{\pi_{d,\alpha}(u+z)}{\pi_{d,\alpha}(u)}-1\right)^2du
&=\int_{\mbb R^d}\frac{\left(\pi_{d,\alpha}(u+z)-\pi_{d,\alpha}(u)\right)^2}{\pi_{d,\alpha}(u)}du\cr
&\le \int_{\mbb R^d}\int_0^1\frac{\langle\nabla\pi_{d,\alpha}(u+sz),z\rangle^2}{\pi_{d,\alpha}(u)}dsdu\cr
&\le |z|^2\int_{\mbb R^d}\int_0^1\frac{|\nabla\pi_{d,\alpha}(u+sz)|^2}{\pi_{d,\alpha}(u)}dsdu.
\end{align*}
According to \eqref{e:aaa} again,  for all $s\in (0,1)$ and $z\in \mbb R^d$,
$$
\frac{\pi_{d,\alpha}(u+sz)}{\pi_{d,\alpha}(u)}
=\frac{1+|u|^{d+\alpha}}{1+|u+sz|^{d+\alpha}}
\le (1+|z|)^{d+\alpha}.
$$
Thus,
\begin{align*}
\int_{\mbb R^d}\pi_{d,\alpha}(u)
\left(\frac{\pi_{d,\alpha}(u+z)}{\pi_{d,\alpha}(u)}-1\right)^2du
&\le C_{d,\alpha}|z|^2(1+|z|)^{d+\alpha}
\int_0^1\int_{\mbb R^d}
\frac{|\nabla\pi_{d,\alpha}(u+sz)|^2}
{\pi_{d,\alpha}(u+sz)}\,du\,ds\cr
&\le C_{d,\alpha}|z|^2(1+|z|)^{d+\alpha}.
\end{align*}
Then, putting all the estimates together, we can obtain that
for $z\in \mbb R^d$ and \(\theta>0\),
\begin{equation}\label{e:proof2}
\Phi_{d,\alpha,\theta}(z)
\le  1+C_{d,\alpha}\theta(\theta+1)|z|^2(1+|z|)^{(d+\alpha)(1+|\theta-1|)}.
\end{equation}

Therefore, the desired assertion for $\Phi_{d,\alpha,\theta}(z)$ follows from \eqref{e:proof1} and \eqref{e:proof2}.
\qed

\section{The Mecke Transform and Change of
Measures}\label{section2}
Let \(E_t=\{(s,z):0\le s\le t,\ z\in\mbb R^d\}\). Let
\(\mathcal{N}_t\) be the space of integer-valued measures on \(E_t\), and set \begin{equation}\label{eq:8-}
\Omega_t=\{(\eta,s,z)\in\mathcal{N}_t\times E_t: \eta\{(s,z)\}\ge1\}.
\end{equation}
For every nonnegative measurable functional \(F\), define a measure \(\mbb M\) on \(\Omega_t\) by
\begin{equation}\label{eq:8}
\mbb M(F)=\mbb E\left(\int_0^t\int_{\mbb R^d}
F(N,s,z)\frac{g_t(s,z)}{W_t(N)}N(ds,dz)\right),
\end{equation}
where
$g_t$ is given by \eqref{def g and A} and
$W_t(N)$ is given by \eqref{e:WN}.
By Proposition \ref{prop:2.2}, $\mbb P(W_t(N)>0)=1$, so \eqref{eq:8} is well defined.
Then, \(\mbb M\) is a probability measure. The marginal
distribution
of $\mbb M$ on $\mathcal N_t$ is $\mbb P$,
where \(\mbb P\) is the law of the Poisson random measure \(N(ds,dz)\). Moreover, for any measurable \(B\subset E_t\),
\begin{equation}\label{select point}
\mbb M((S,Z)\in B | N)=\frac{1}{W_t(N)}\int_B g_t(s,z) N(ds,dz).
\end{equation}
This means that \((S,Z)\) is an atom of \(N\), selected conditionally on \(N\) with weight proportional to \(g_t(s,z)\).

By the Mecke formula
established in \cite[Satz 3.1]{Mecke67} (see also \cite[Lemma 2.3]{B06}),
we can rewrite \eqref{eq:8} as
\begin{equation}\label{eq:9}
\mbb M(F)=\int_0^t\int_{\mbb R^d}\int_{{\mathcal N}_t}\frac{g_t(s,z)}{W_t(\eta)+g_t(s,z)}
F(\eta+\delta_{(s,z)},s,z)\,\mbb P(d\eta)\,\nu_{d,\alpha}(dz)\,ds.
\end{equation}

For \(w>0\), let
\begin{equation}\label{def H and B}
H(w)=((w+1)/w)^{1/(d+\alpha)},\quad
B_{d,\alpha}(w)=c_{d,\alpha}J_{d,\alpha}
w^{-\alpha/(d+\alpha)}(w+1)^{-d/(d+\alpha)}.
\end{equation}

\begin{lem1}\label{le:2.6}
Let $
D_{d,\alpha}(z)$ and $
\Phi_{d,\alpha,\theta}(z)$ be defined in \eqref{D and Phi}, and let $\mathcal W(N)$ be defined by \eqref{W_alpha}. Then, the following two statements hold.
\begin{itemize}
\item[{\rm(1)}] There is a constant $C_{d,\alpha}>0$ such that for every \(h>0\) and every \(\mbb R^d\)-valued
random variable \(\xi\) satisfying \(|\xi|\le h\),
$$
\mbb E\left[
B_{d,\alpha}(\mathcal W(N))
D_{d,\alpha}
\big(H(\mathcal W(N))\xi\big)
\right]
\le C_{d,\alpha} \min\left\{\log(1+h),h^2\right\}.
$$

\item[{\rm(2)}]
For every $q>1$, $h>0$ and every $\mbb R^d$-valued random variable
$\xi$ satisfying $|\xi|\le h$,
\begin{equation}\label{ineq:poly-new}\begin{split}
 \mbb E&\left[
B_{d,\alpha}(\mathcal W(N))
\Phi_{d,\alpha,q-1}
\left(H(\mathcal W(N))\xi\right)
\right]\\
& \le
\begin{cases}
1+C^q_{d,\alpha}q^{dq/\alpha}q(q-1)h^2,
&\,\, 0<h\le1,\\[2mm]
C_{d,\alpha}^q q^{dq/\alpha}
(1+h)^{(d+\alpha)(q-1)},
&\,\, h\ge1.
\end{cases}
\end{split}\end{equation}
\end{itemize}
\end{lem1}

\proof (1) According to Lemma \ref{le:2.4}(1), for every \(h>0\), $w>0$ and every \(\mbb R^d\)-valued
random variable \(\xi\) satisfying \(|\xi|\le h\),
\begin{align*}
B_{d,\alpha}(w)D_{d,\alpha}\left(H(w)\xi\right)
&\le C_{d,\alpha} B_{d,\alpha}(w) \min\left\{\log(1+H(w)h), H^2(w)h^2\right\}\\
&\le C_{d,\alpha} B_{d,\alpha}(w)\min\left\{\max\{H(w),1\}\log(1+h), H^2(w)h^2\right\}\\
&\le C_{d,\alpha} B_{d,\alpha}(w)H^2(w)\min\left\{\log(1+h), h^2\right\}\\
&\le  C_{d,\alpha}w^{-(\alpha+2)/(d+\alpha)}
(1+w)^{(2-d)/(d+\alpha)}
\min\left\{\log(1+h),h^2\right\}\\
&\le C_{d,\alpha}\min\left\{\log(1+h),h^2\right\}
\begin{cases}
1,& w\ge1,\\
w^{-(\alpha+2)/(d+\alpha)},&0<w<1,
\end{cases}
\end{align*}
where the second inequality is due to
\[
\log(1+ab)\le \max\{a,1\}\log(1+b),\quad a,b\ge0,
\]
in the third inequality we used the fact that \(H(\cdot)\ge1\), and the fourth inequality follows from the definitions of \(B_{d,\alpha}\) and \(H\) given in
\eqref{def H and B}.
Hence, the assertion (1) follows from Proposition \ref{prop:2.2}.

(2) By \eqref{eq:9} and the fact that \( g_t(s,z)\nu_{d,\alpha}(dz)=A_t(s,z)\,dz,\) we obtain
\[ 1 = \int_0^t\int_{\mbb R^d} \mbb E\left[ \frac{A_t(s,z)} {W_t(N)+g_t(s,z)} \right]dz\,ds. \]
By taking  $z=a_t(s)u$ and $a_t(s)^{-\alpha}ds =dr$ as in the proof of Proposition \ref{prop:2.2},
we further get
\[
1=\mbb E\left[ c_{d,\alpha}\int_{\mbb R^d} \frac{du}{W_t(N)+(1+W_t(N))|u|^{d+\alpha}} \right].
\]
For $w>0$, letting  $v=H(w)u$ gives
\[ c_{d,\alpha}\int_{\mbb R^d} \frac{du}{w+(1+w)|u|^{d+\alpha}} = c_{d,\alpha} J_{d,\alpha} w^{-\alpha/(d+\alpha)}(1+w)^{-d/(d+\alpha)} = B_{d,\alpha}(w). \] Hence
\begin{align}\label{prob of B alpha}
\mbb E B_{d,\alpha}(W_t(N))=1.
\end{align}

By Lemma \ref{le:2.4}(2), for every $z\in\mbb R^d$,
\begin{equation}\label{a upper bound of Phi}
\Phi_{d,\alpha,q-1}(z)-1
\le
C_{d,\alpha}q(q-1)|z|^2
(1+|z|)^{\rho_q},
\end{equation} where $$\rho_q=(d+\alpha)(1+|q-2|).$$

(i) First, suppose that $0\le h\le1$. By \eqref{a upper bound of Phi},
\[
\Phi_{d,\alpha,q-1}(H(w)\xi)-1\le
C_{d,\alpha}q(q-1)
H^2(w)h^2
\left(1+H(w)h\right)^{\rho_q}.
\]
Since $H(w)\ge1$ and $h\le1$, \(1+H(w)h\le 2H(w),\) and so
\[
\Phi_{d,\alpha,q-1}(H(w)\xi)-1
\le
C_{d,\alpha}q(q-1)
2^{\rho_q}
H(w)^{\rho_q+2}
h^2.
\]
Therefore,
\begin{equation}\label{ineq:Phi-1}\begin{split}
 &\mbb E\left[
B_{d,\alpha}(\mathcal W(N))
(
\Phi_{d,\alpha,q-1}(H(\mathcal W(N))\xi)-1
)
\right] \\
&
\le
C_{d,\alpha}q(q-1)
2^{\rho_q}
h^2
\mbb E\left[
B_{d,\alpha}(\mathcal W(N))H(\mathcal W(N))^{\rho_q+2}
\right].
\end{split}\end{equation}
By the definitions of $B_{d,\alpha}$ and $H$ in \eqref{def H and B},
\[
\begin{aligned}
B_{d,\alpha}(w)H(w)^{\rho_q+2}
&=
c_{d,\alpha}J_{d,\alpha}\left(
w^{-\rho^{*}_q}(1+w)^{\rho^{*}_q-1}
\right)\cr
&\le c_{d,\alpha}J_{d,\alpha}
\begin{cases}
2^{\rho^{*}_q-1}w^{-\rho^{*}_q},& 0<w\le 1,\\
2^{\rho^{*}_q-1},&w>1
\end{cases}\cr
&\le c_{d,\alpha}J_{d,\alpha}2^{\rho^{*}_q-1}
\left(1+w^{-\rho^{*}_q}\right),
\end{aligned}
\]
where
\begin{align}\label{est of rho'q}
\rho^{*}_q:=\frac{\rho_q+2+\alpha}{d+\alpha}\in(1,q+C_{d,\alpha}).
\end{align}
Then, by Proposition \ref{prop:2.2},
\[
\mbb E\left[
B_{d,\alpha}(\mathcal W(N))H(\mathcal W(N))^{\rho_q+2}
\right]
\le
c_{d,\alpha}J_{d,\alpha}
2^{\rho^{*}_q-1}
\left[
1+
\frac{C_1\Gamma(\rho^{*}_q/\beta)}
{\beta\Gamma(\rho^{*}_q)}
C_2^{-\rho^{*}_q/\beta}
\right].
\]
Furthermore, according to Stirling's formula,
\[
\frac{\Gamma(s/\beta)}{\Gamma(s)}
\le
C_0^{\,s}
s^{(1/\beta-1)s},
\quad s\ge1,
\]
where $C_0$ is a positive constant independent of $s$.
Then, we can get from \eqref{est of rho'q} that
\[
\frac{C_1\Gamma(\rho^{*}_q/\beta)}
{\beta\Gamma(\rho^{*}_q)}
C_2^{-\rho^{*}_q/\beta}\le C^q_{d,\alpha}q^{dq/\alpha}.
\]
Together with \eqref{ineq:Phi-1}, it implies that
\[
\mbb E\left[
B_{d,\alpha}(\mathcal W(N))
\left(
\Phi_{d,\alpha,q-1}(H(\mathcal W(N))\xi)-1
\right)
\right]
\le C^q_{d,\alpha}q(q-1)q^{dq/\alpha}h^2.
\]
Then
\[
\mbb E\left[
B_{d,\alpha}(\mathcal W(N))
\Phi_{d,\alpha,q-1}(H(\mathcal W(N))\xi)
\right]
\le 1+C^q_{d,\alpha}q^{dq/\alpha}q(q-1)h^2
\]
due to \eqref{prob of B alpha}.

(ii) Second, suppose that $h\ge1$. By Lemma \ref{le:2.4}(2),
\[
\Phi_{d,\alpha,q-1}(H(w)\xi)
\le
\left(1+hH(w)\right)^{(d+\alpha)(q-1)}\le(1+h)^{(d+\alpha)(q-1)}
H(w)^{(d+\alpha)(q-1)},
\]
where the second inequality is due to $H(w)\ge1$. It follows that
\[
\begin{aligned}
\mbb E\left[
B_{d,\alpha}(\mathcal W(N))
\Phi_{d,\alpha,q-1}(H(\mathcal W(N))\xi)
\right]&\le
(1+h)^{(d+\alpha)(q-1)}
\mbb E\left[
B_{d,\alpha}(\mathcal W(N))
H(\mathcal W(N))^{(d+\alpha)(q-1)}
\right]\cr
&\le
(1+h)^{(d+\alpha)(q-1)}
\mbb E\left[
B_{d,\alpha}(\mathcal W(N))
H(\mathcal W(N))^{\rho_q+2}
\right].
\end{aligned}
\]
Using the same arguments as in case (i), we get
\[
\mbb E\left[
B_{d,\alpha}(\mathcal W(N))
H(\mathcal W(N))^{(d+\alpha)(q-1)}
\right]
\le
C_{d,\alpha}^q q^{dq/\alpha}.
\]
Therefore,
\[
\mbb E\left[
B_{d,\alpha}(\mathcal W(N))
\Phi_{d,\alpha,q-1}(H(\mathcal W(N))\xi)
\right]
\le
C_{d,\alpha}^q q^{dq/\alpha}
(1+h)^{(d+\alpha)(q-1)}.
\]

Combining with both estimates for the cases $0<h\le1$ and $h\ge1$ proves
\eqref{ineq:poly-new}. The proof is complete. \qed

Given an integer-valued measure \(\eta\), let \(\Delta_\cdot(\eta)\) be an
\(\mbb R^d\)-valued functional satisfying
\begin{equation}\label{def shift}
\frac{|\Delta_s(\eta)|}{a_t(s)}\le h_t,\quad  0\le s\le t
\end{equation}
with \(h_t<\infty\). Define
\begin{equation}\label{map}
\Theta(\eta+\delta_{(s,z)},s,z)=(\eta+\delta_{(s,z-\Delta_s(\eta))},s,z-\Delta_s(\eta))
\end{equation}
and
\begin{equation}\label{def R}
R(\eta,s,z)=\frac{A_t(s,z-\Delta_s(\bar{\eta}))}{A_t(s,z)}\frac{W_t(\eta)}{
W_t(\eta)-g_t(s,z)+g_t(s,z-\Delta_s(\bar{\eta}))},
\end{equation}
where
\[
\bar{\eta}=\eta-\delta_{(s,z)}.
\]
By \eqref{eq:9} and Proposition \ref{prop:2.2},
$$
\mbb M(W_t(\bar{\eta})=0)
=\int_0^t\int_{\mbb R^d}\int_{\mathcal N_t}\frac{g_t(s,z)}{W_t(\xi)+g_t(s,z)}\mathbf{1}_
{\{W_t(\xi)=0\}}\,\mbb P(d\xi)\,\nu_{d,\alpha}(dz)\,ds=0.
$$
Note that $g_t\ge0$ and
$$
W_t(\eta)-g_t(s,z)
  +g_t\left(s,z-\Delta_s(\bar{\eta})\right)=
W_t(\bar{\eta})
+g_t\left(s,z-\Delta_s(\bar{\eta})\right).
$$
Consequently,
$$
W_t(\eta)-g_t(s,z)
+g_t\left(s,z-\Delta_s(\bar{\eta})\right)>0,
\quad \mbb M\text{-a.s.}
$$
Thus, \eqref{def R} is well defined and strictly positive $\mbb M$-a.s.
\begin{pro1}\label{le:2.7}
The following statements hold.
\begin{itemize}
\item[{\rm(1)}] \(\mbb M(R)=1\). Let \(d\mbb Q=R\,d\mbb M\). Then, under \(\mbb Q\),
\begin{equation}\label{N and ND}
N^\Delta:=N-\delta_{(S,Z)}+\delta_{(S,Z-\Delta_S(\bar{N}))}
\end{equation}
has the law \(\mbb P\).
That is, $N^\Delta$ under \(\mbb Q\) has the same law as $N$ under  \(\mbb M\).

\item[{\rm(2)}] There exists a constant \(C_{d,\alpha}>0\) such that \[
\mbb M(R\log R)\le C_{d,\alpha}\min\left\{\log(1+h_t),h_t^2\right\}.
\]

\item[{\rm(3)}] There exists a constant $C_{d,\alpha}>0$ such that for any \(q>1\),
\[
\mbb M(R^q)
\le
\begin{cases}
1+
C_{d,\alpha}^q q^{dq/\alpha}
 q(q-1)h_t^2,
&\quad 0\le h_t\le1,\\[2mm]
C_{d,\alpha}^q q^{dq/\alpha}
(1+h_t)^{(d+\alpha)(q-1)},
&\quad h_t>1.
\end{cases}
\]
\end{itemize}
\end{pro1}

\proof (1) Since \(g_t(s,z)\nu_{d,\alpha}(dz)=A_t(s,z)\,dz\), \eqref{eq:9} may be rewritten as
\[
\mbb M(F)=\int_0^t\int_{\mbb R^d}\int_{{\mathcal N}_t}\frac{A_t(s,z)}
{W_t(\eta)+g_t(s,z)}F(\eta+\delta_{(s,z)},s,z)\,\mbb{P}(d\eta)\,dz\,ds.
\]
Using \eqref{map} and \eqref{def R}, we further have
\begin{align*}
\mbb M(R(F\circ \Theta))&=\int_0^t\int_{\mbb R^d}\int_{{\mathcal N}_t}
\frac{A_t(s,z)}{W_t(\eta)+g_t(s,z)}R(\eta+\delta_{(s,z)},s,z)
F(\Theta(\eta+\delta_{(s,z)},s,z))
\mbb P(d\eta)dzds\\
&=\int_0^t\int_{\mbb R^d}\int_{{\mathcal N}_t}
\frac{A_t(s,z-\Delta_s(\eta))}{W_t(\eta)+g_t(s,z-\Delta_s(\eta))}
F(\eta+\delta_{(s,z-\Delta_s(\eta))},s,z-\Delta_s(\eta)
)\mbb P(d\eta)dzds\\
&=
\int_0^t\int_{\mbb R^d}\int_{{\mathcal N}_t}
\frac{A_t(s,u)}{W_t(\eta)+g_t(s,u)}F(\eta+\delta_{(s,u)},s,u)
\mbb P(d\eta)duds=\mbb M(F),
\end{align*}
where in the second equality we used the fact that
\begin{equation}\label{e:RR}R(\eta+\delta_{(s,z)},s,z)
=\frac{A_t(s,z-\Delta_s(\eta))}{A_t(s,z)}
\frac{W_t(\eta)+g_t(s,z)}{W_t(\eta)+g_t(s,z-\Delta_s(\eta))},
\end{equation}
and the last equality follows from a change of variables $u=z-\Delta_s(\eta)$.
In particular, taking \(F=1\) gives \(\mbb M(R)=1\).

Furthermore, note that
$$
\Theta(\eta,s,z)=(\bar\eta+\delta_{(s,z-\Delta_s(\bar \eta))},
s,z-\Delta_s(\bar \eta)).
$$
Then, for any bounded measurable function $G$ on ${\mathcal N}_t$,
$$G(N^\Delta)=G(N\circ \Theta).$$ Thus,
$$\mbb Q(G(N^\Delta))=\mbb M(RG(N^\Delta))=\mbb M(RG(N\circ \Theta))=\mbb M (G(N)).$$
This completes the proof of the assertion (1).

(2) By \eqref{e:RR} and a change of variables \(u=z-\Delta_s(\eta)\), we have
\begin{align*}
R(\eta+\delta_{(s,z)},s,z)&=\frac{A_t(s,u)}{A_t(s,u+\Delta_s(\eta))}
\frac{W_t(\eta)+g_t(s,u+\Delta_s(\eta))}
{W_t(\eta)+g_t(s,u)}\\
&=\frac{a_t(s)^{d+\alpha}+|u+\Delta_s(\eta)|^{d+\alpha}}
{a_t(s)^{d+\alpha}+|u|^{d+\alpha}}
\frac{W_t(\eta)+\frac{|u+\Delta_s(\eta)|^{d+\alpha}}
{a_t(s)^{d+\alpha}+|u+\Delta_s(\eta)|^{d+\alpha}}}
{W_t(\eta)+\frac{|u|^{d+\alpha}}{a_t(s)^{d+\alpha}+|u|^{d+\alpha}}}\\
&=\frac{|u+\Delta_s(\eta)|^{d+\alpha}
+W_t(\eta)\left[a_t(s)^{d+\alpha}+|u+\Delta_s(\eta)|^{d+\alpha}\right]}
{|u|^{d+\alpha}+W_t(\eta)\left[a_t(s)^{d+\alpha}+|u|^{d+\alpha}\right]}\\
&=
\frac{W_t(\eta)+(W_t(\eta)+1)
\left|\frac{u}{a_t(s)}+\frac{\Delta_s(\eta)}{a_t(s)}\right|^{d+\alpha}}
{W_t(\eta)+(W_t(\eta)+1)\left|\frac{u}{a_t(s)}\right|^{d+\alpha}}.
\end{align*}
This together with \eqref{eq:9} yields that
\begin{align*}
\mbb M
(R\log R)&=\int_0^t\int_{\mbb R^d}\int_{\mathcal{N}_t}
\frac{A_t(s,z)}{W_t(\eta)+g_t(s,z)}
R(\eta+\delta_{(s,z)},s,z)
\log R(\eta+\delta_{(s,z)},s,z)
\mbb P(d\eta)dzds\cr
&=\int_0^t\int_{\mbb R^d}\int_{\mathcal{N}_t}
\frac{A_t(s,z-\Delta_s(\eta))}
{W_t(\eta)+g_t(s,z-\Delta_s(\eta))}
\log R(\eta+\delta_{(s,z)},s,z)
\mbb P(d\eta)dzds\\
&=\int_0^t\int_{\mbb R^d}\int_{{\mathcal N}_t}
\frac{c_{d,\alpha}}{a_t(s)^{d+\alpha}}
\frac{1}{W_t(\eta)+(W_t(\eta)+1)
\left|\frac{u}{a_t(s)}\right|^{d+\alpha}}\\
&\qquad\qquad\qquad\times\log
\frac{W_t(\eta)+(W_t(\eta)+1)
\left|\frac{u}{a_t(s)}+\frac{\Delta_s(\eta)}{a_t(s)}\right|^{d+\alpha}}
{W_t(\eta)+(W_t(\eta)+1)
\left|\frac{u}{a_t(s)}\right|^{d+\alpha}}
\mbb P(d\eta)duds,
\end{align*}
where the third equality follows by setting \(u=z-\Delta_s(\eta)\).

Now set
\[
v=\frac{u}{a_t(s)},\quad r=H(W_t(\eta))v.
\]
Then
\[
\begin{aligned}
\mbb M(R\log R)
&=\int_0^t\int_{\mbb R^d}\int_{{\mathcal N}_t}
\frac{c_{d,\alpha}}{a_t(s)^\alpha}
\frac{H(W_t(\eta))^{-d}}{W_t(\eta)(1+|r|^{d+\alpha})}\log
\frac{1+\left|r+H(W_t(\eta))\frac{\Delta_s(\eta)}{a_t(s)}\right|^{d+\alpha}}
{1+|r|^{d+\alpha}}\mbb P(d\eta)drds\cr
&=\int_0^t\int_{\mathcal{N}_t}\frac{B_{d,\alpha}(W_t(\eta))}{a_t(s)^\alpha}
\left[\int_{\mbb R^d}\pi_{d,\alpha}(r)\log\frac{\pi_{d,\alpha}(r)}{\pi_{d,\alpha}
\left(r+H(W_t(\eta))\frac{\Delta_s(\eta)}{a_t(s)}\right)}dr
\right]\mbb P(d\eta)ds\cr
&=\int_0^t\mbb E\left[\frac{B_{d,\alpha}(W_t(N))}{a_t(s)^\alpha}
D_{d,\alpha}\left(H(W_t(N))\frac{\Delta_s(N)}{a_t(s)}\right)\right]ds,
\end{aligned}
\]
where \(\pi_{d,\alpha}\), \(D_{d,\alpha}\), \(H\) and \(B_{d,\alpha}\) are given by \eqref{J and pi}, \eqref{D and Phi} and \eqref{def H and B}, respectively.
Furthermore, define the increasing time change
\[
\rho_t(s)=\left(\int_0^t e^{-\alpha Kr}\,dr\right)^{-1}
\int_0^s e^{-\alpha Kr}\,dr,
\]
and let \(\tau_t:[0,1]\to[0,t]\) be its inverse. Then
\(d\rho_t(s)=a_t(s)^{-\alpha}ds\). For \(u\in[0,1]\), write
\[
\xi_u(N)=\frac{\Delta_{\tau_t(u)}(N)}{a_t(\tau_t(u))}.
\]
Changing variables from \(s\) to \(u=\rho_t(s)\) gives
\begin{equation}\label{eq:34}
\mbb M(R \log R )=\int_0^1
\mbb E\left[B_{d,\alpha}(W_t(N))D_{d,\alpha}\left(H(W_t(N))\xi_u(N)\right)\right]du.
\end{equation}
By \eqref{def shift}, \(|\xi_u(N)|\le h_t\) for all $u\in [0,1]$. Combining these two estimates above with Lemma \ref{le:2.6}(1) yields the assertion (2).

(3) Using \eqref{eq:9} and the change of variables
\(u=z-\Delta_s(\eta)\), we can find that
\[
\begin{aligned}
\mbb M(R^q)
&=\int_0^t\int_{\mbb R^d}\int_{\mathcal{N}_t}
\frac{A_t(s,z-\Delta_s(\eta))}
{W_t(\eta)+g_t(s,z-\Delta_s(\eta))}
( R(\eta+\delta_{(s,z)},s,z))^{q-1}
\mbb P(d\eta)dzds\\
&=\int_0^t\int_{\mbb R^d}\int_{{\mathcal N}_t}
\frac{c_{d,\alpha}}{a_t(s)^{d+\alpha}}
\frac{1}{W_t(\eta)+(W_t(\eta)+1)
\left|\frac{u}{a_t(s)}\right|^{d+\alpha}}\\
&\qquad\qquad\qquad\times\left(
\frac{W_t(\eta)+(W_t(\eta)+1)
\left|\frac{u}{a_t(s)}+\frac{\Delta_s(\eta)}{a_t(s)}\right|^{d+\alpha}}
{W_t(\eta)+(W_t(\eta)+1)
\left|\frac{u}{a_t(s)}\right|^{d+\alpha}}\right)^{q-1}
\mbb P(d\eta)duds.
\end{aligned}
\]
Set \(v=u/a_t(s)\) and \(r=H(W_t(\eta))v\). According to
the definitions of \(B_{d,\alpha}\) and \(\pi_{d,\alpha}\), we arrive at
\[
\begin{aligned}
\mbb M(R^q)
&=\int_0^t\mbb E\left[
\frac{B_{d,\alpha}(W_t(N))}{a_t(s)^\alpha}
\Phi_{d,\alpha,q-1}\left(
H(W_t(N))\frac{\Delta_s(N)}{a_t(s)}
\right)\right]ds.
\end{aligned}
\]
Using the same time change \(u=\rho_t(s)\) and the notation \(\xi_u\)
introduced in part (2), we obtain
\[
\mbb M(R^q)=\int_0^1\mbb E\left[
B_{d,\alpha}(W_t(N))
\Phi_{d,\alpha,q-1}\left(
H(W_t(N))\xi_u(N)
\right)\right]du.
\]
On the other hand, by \eqref{def shift},
$
|\xi_u(N)|\le h_t$ for all $0\le u\le1.$
Consequently, Lemma \ref{le:2.6}(2) implies that for all $0<u\le 1$,
\[
\begin{aligned}
&\mbb E\left[
B_{d,\alpha}(W_t(N))
\Phi_{d,\alpha,q-1}\left(
H(W_t(N))\xi_u(N)
\right)\right]\cr
&\le
\begin{cases}
1+
C_{d,\alpha}^q q^{dq/\alpha} q(q-1)
 h_t^2,
&\quad h_t\le1,\\[2mm]
C_{d,\alpha}^q q^{dq/\alpha}
(1+h_t)^{(d+\alpha)(q-1)},
&\quad h_t>1.
\end{cases}
\end{aligned}
\]

Therefore,
\[
\mbb M(R^q)
\le
\begin{cases}
1+
C_{d,\alpha}^q q^{dq/\alpha}
 q(q-1)h_t^2,
&\quad h_t\le1,\\[2mm]
C_{d,\alpha}^q q^{dq/\alpha}
(1+h_t)^{(d+\alpha)(q-1)},
&\quad h_t>1,
\end{cases}
\]
which proves the assertion (3).
\qed

\section{Proof of Theorem \ref{main result} and Applications}\label{section4}

\subsection{Proof of Theorem \ref{main result}}
Fix \(t>0\) and \(x,y\in\mbb R^d\). For any
\(\eta\in{\mathcal N}_t\), consider two strong solutions
\(X^x(\eta)\) and \(Y^y(\eta)\) driven by the same symmetric $\alpha$-stable noise generated
by \(\eta\), and with starting points $x$ and $y$ respectively. Set
\begin{equation}\label{E:DE}
\Delta_s(\eta)=Y^y_s(\eta)-X^x_s(\eta),\quad s\ge0.
\end{equation}
The common additive jumps cancel in the difference above, so
\(s\mapsto \Delta_s(\eta)\) is continuous on $[0,\infty)$. The monotonicity condition
\eqref{ass of b} and Gronwall's inequality give
\begin{equation}\label{differ of processes}
|\Delta_s(\eta)|\le e^{Ks}|x-y|,\quad 0\le s\le t,
\end{equation}
and so
\begin{equation}\label{ineq:18}
  \frac{|\Delta_s(\eta)|}{a_t(s)}\le \frac{|x-y|}{\left(\int_0^te^{-\alpha Kr}\,dr\right)^{1/\alpha}}=\chi(|x-y|,t).
\end{equation}

Define
\[
\hat{X}^x=X^x(N),\quad \hat{Y}^y=Y^y(N^\Delta),
\]
where \(N\) is the original Poisson random measure, and
\[
N^\Delta=N-\delta_{(S,Z)}+\delta_{(S,Z-\Delta_S(\bar{N}))},\quad \bar{N}=N-\delta_{(S,Z)}
\]
with a selected random point \((S,Z)\) satisfying \eqref{select point}.
By \eqref{eq:8} and the fact that the marginal
 distribution
 of $\mbb M$ on $\mathcal N_t$ is $\mbb P$, the law of \(\hat{X}^x_t\) under \(\mbb M\) is \(P_t(x,\cdot)\). On the other hand, according to Proposition \ref{le:2.7}(1), the law of \(\hat{Y}^y_t\) under \(\mbb Q\) is \(P_t(y,\cdot)\).

Note that \(N\) and \(N^\Delta\) are the same before the time \(S\), and, at the selected time \(S\),
\[
\begin{aligned}
Y^y_S(N^\Delta)&=Y^y_{S-}(\bar{N})
+Z-\Delta_S(\bar{N})=Y^y_{S-}(\bar{N})+Z-\Delta_{S-}(\bar{N})\cr
&=Y^y_{S-}(\bar{N})+Z-(Y^y_{S-}(\bar{N})-X^x_{S-}(\bar{N}))\cr
&=X^{x}_{S-}(\bar{N})+Z=X^{x}_{S-}(N)+Z=X^x_S(N),
\end{aligned}
\] where in the second equality we used the fact that \(s\mapsto \Delta_s(\eta)\) is continuous on $[0,\infty)$, and the fifth equality follows from the fact that $N$ and $\bar N$ are the same before the time $S$.
For every \(\ell>S\), the two driven noises have identical increments. Hence,
$
\hat{X}^x_\ell=\hat{Y}^y_\ell$ for all $\ell\ge S.$
Recall that the selected atom \((S,Z)\) is chosen under the measure \(\mbb M\), which is  defined on the space \(\Omega_t\); see \eqref{eq:8-}. It follows that \(S\le t\), and, in particular, we have
$\mbb Q$-a.s.
\begin{equation}\label{eq:18}
\hat{X}^x_t=\hat{Y}^y_t.
\end{equation}

We are now in a position to present the

\noindent{\it Proof of Theorem $\ref{main result}$.} (1) Let \(f\ge1\) and \(t>0\). According to \eqref{finite moment}, Proposition \ref{le:2.7}(2) and \eqref{ineq:18} as well as Young's inequality, we have
\[
\begin{aligned}
P_t\log f(y)&=\mbb Q(\log f(\hat{Y}^y_t))=\mbb Q(\log f(\hat{X}^x_t))=
\mbb M(R\log f(\hat{X}^x_t))\cr
&\le \log\mbb M f(\hat{X}^x_t)+\mbb M(R\log R)\cr
&\le \log P_tf(x)
+C_{d,\alpha}
\min\left\{\log\left(1+
\chi(|x-y|,t)\right),
\chi^2(|x-y|,t)\right\}.
\end{aligned}
\]
Then, the desired assertion follows from the fact that $$\min\{\log(1+r),
r^2
\}\le c_0\begin{cases} r^2,&\quad r\in [0,1],\\
\log(1+r),&\quad r\in (1,\infty).\end{cases}$$

(2) Let  $f\ge0$ and $t>0$. For \(p>1\), let
\[
q=\frac{p}{p-1}.
\]
An application of H\"older's inequality gives
\[\begin{aligned}
\left(P_tf(y)\right)^p&=\left(\mbb Q f(\hat{Y}^y_t)\right)^p=\left(\mbb Q f(\hat{X}^x_t)\right)^p=\left(\mbb M Rf(\hat{X}^x_t)\right)^p\\
&\le \mbb M( f(\hat{X}^x_t)^p) (\mbb M(R^q))^{p-1}= P_tf^p(x)\left(\mbb M(R^q)\right)^{p-1}.
\end{aligned}
\]
Furthermore, according to Proposition \ref{le:2.7}(3),
\[
(P_tf(y))^p\le P_tf^p(x)
\begin{cases}
\left(1+
C_{d,\alpha}^{\frac{p}{p-1}} \left(\frac{p}{p-1}\right)^{\frac{dp}{\alpha(p-1)}} \frac{p}{(p-1)^2}
\chi^2(|x-y|,t)\right)^{p-1},
&\quad
\chi(|x-y|,t)\le1,\cr
C_{d,\alpha}^p \left(\frac{p}{p-1}\right)^{\frac{dp}{\alpha}}
(1+
\chi(|x-y|,t))^{d+\alpha},
&\quad
\chi(|x-y|,t)>1,
\end{cases}\]
which, along with the inequality
$$(1+r)^{p-1}\le 1+(p-1)(1+r)^{(p-2)\vee0}r,\quad r>0,$$ yields, when
$\chi(|x-y|,t)\le1$,
$$
(P_tf(y))^p\le P_tf^p(x)
\left[1+(p-1)\left(1+C_{d,\alpha}^{\frac{p}{p-1}} \left(\frac{p}{p-1}\right)^{\frac{dp}{\alpha(p-1)}} \frac{p}{(p-1)^2}\right)^{1+((p-2)\vee0)}
\chi^2(|x-y|,t)\right].
$$
We finish the proof.\qed

\begin{rem1}\label{rem on gt}\rm
We briefly explain the choice of the weight $g_t(s,z)$, which is crucial for the proof of Theorem \ref{main result}. Recall that the
L\'evy measure of a symmetric $\alpha$-stable process $L^\alpha$
\[
\nu_{d,\alpha}(dz)
=
c_{d,\alpha}|z|^{-d-\alpha}\,dz
\]
has infinite mass near the origin. Thus, on a finite time interval,
the Poisson random measure $N(ds,dz)$ has infinitely many small jumps, and one
cannot select a jump uniformly among all its atoms. Instead, we select
one atom with conditional weight
$$
\frac{g_t(s,z)}{W_t(N)}\quad \hbox{ with }\quad
W_t(N)
=
\int_0^t\int_{\mbb R^d}
g_t(s,z)\,N(ds,dz).
$$
Accordingly, we require
$$
0\le g_t(s,z)\le1,
\quad
\int_0^t\int_{\mbb R^d}
g_t(s,z)\,\nu_{d,\alpha}(dz)\,ds<\infty.
$$
Since
$$
\nu_{d,\alpha}(dz)
\sim |z|^{-d-\alpha}\,dz
\quad\text{as}~|z|\to0,
$$
the weight $g_t(s,z)$ should behave like $|z|^{d+\alpha}$ near the origin in
order to compensate for the singularity of the L\'evy measure $\nu_{d,\alpha}(dz)$.

On the other hand, the coupling argument naturally provides the normalization
scale $a_t(s)$ for the displacement $\Delta_s(\eta)$, defined by \eqref{E:DE}, of two strong solutions to the SDE \eqref{SDE}
driven by the same symmetric $\alpha$-stable noise and starting from two different initial points. To measure the
jump size $z$ on the same scale, we write $z=a_t(s)u.$
Together with the required property
$g_t(s,z)\asymp |z|^{d+\alpha}$ near the origin, this suggests the choice \eqref{def g and A} for the weight $g_t(s,z)$.
In particular,
$$
g_t(s,a_t(s)u)
=
\frac{|u|^{d+\alpha}}
{1+|u|^{d+\alpha}},
$$
which is independent of $s$ and $t$.

Other admissible weights may also be possible; the definition \eqref{def g and A} for the weight $g_t(s,z)$ is convenient because it is particularly
tractable and well adapted to the homogeneous scaling of the L\'evy measure $\nu_{d,\alpha}(dz)$. In particular, it gives the explicit
density $A_t(s,z)$ in \eqref{def g and A}, and, after normalizing both $z$ and the displacement $\Delta_s(\eta)$
by $a_t(s)$, the ratio
$$
\frac{A_t(s,z-\Delta_s)}{A_t(s,z)}
$$
depends only on the normalized variables, and is independent of $s$ and $t$. Consequently,
the Radon--Nikodym derivative $R$ defined by \eqref{def R} reduces to an explicit form \eqref{e:RR}, which is
particularly useful for the subsequent estimates of $\mbb M(R\log R)$ and
$\mbb M(R^q)$.
\end{rem1}

\subsection{Applications}

Below, we consider some applications of Theorem \ref{main result}. For two probability measures \(\mu_1,\mu_2\) on \(\mbb R^d\) and any distance-like function
$\rho:\mbb R^d\times \mbb R^d\to [0,\infty)$,
define
the \(W_1\)-distance induced by \(\rho\) as follows
\[
 W_{1,\rho}(\mu_1,\mu_2)
 :=
 \inf_{\pi\in\mathscr C(\mu_1,\mu_2)}
 \int_{\mbb R^d\times\mbb R^d}
 \rho(x,y)\,\pi(dx,dy),
\]
where \(\mathscr C(\mu_1,\mu_2)\) is the family of all probability measures on \(\mbb R^d\times\mbb R^d\) having \(\mu_1\) and \(\mu_2\)
as marginals.  For any probability measure \(\mu\) and any nonnegative measurable function \(f\), define
\[
(f\mu)(A):=\int_A f(x)\mu(dx),\quad A\in\mathcal B(\mbb R^d).
\]
For any probability measures \(\mu_1\) and \(\mu_2\), the relative entropy between $\mu_1$ and $\mu_2$ is defined as
\[
\mathrm{Ent}(\mu_1|\mu_2):=
\begin{cases}
\displaystyle \int \log\left(\frac{d\mu_1}{d\mu_2}\right)d\mu_1  &\quad  \mathrm{if}~\frac{d\mu_1}{d\mu_2}~\mathrm{exists};\cr
+\infty  &\quad \mathrm{otherwise}.
\end{cases}
\]

It is well known that, when the constant $K<0$ in \eqref{ass of b}, the SDE \eqref{SDE} has a unique invariant probability measure, which is denoted by $\mu$ in the following. Indeed, in this case, the drift $b$ satisfies the so-called
dissipative condition, this assertion can be directly checked by applying the synchronous coupling; e.g.\ see \cite[Theorem 1.1]{JWang2016} for the details.

On the other hand, when $K<0$, for any $r>0$,
$$
\chi(r,t)=\left(\frac{\alpha K }{1-e^{-\alpha Kt}}\right)^{1/\alpha}r
\sim
\begin{cases} t^{-1/\alpha}r,&\quad
t\to 0,\\
(-\alpha K)^{1/\alpha} e^{Kt} r,&\quad
t\to \infty.\end{cases}$$

As an application of Theorem \ref{main result}(1), we have the following entropy--transportation inequality.
\begin{pro1}\label{thm:entropy-transport}
Suppose that $K<0$ in \eqref{ass of b}. Let \(\mu\) be the unique invariant probability
measure of \((P_t)_{t\ge0}\), and let \(P_t^*\) denote the adjoint of \(P_t\) in
\(L^2(\mu)\). Then, there is a constant $C_{d,\alpha}>0$ such that for any measurable function \(f\ge0\) satisfying \(\mu(f)=1\),  we have
\[
 \mathrm{Ent}\left(P_t^*f\mu|\mu\right)=
\int_{\mbb R^d}
(P_t^*f)\log(P_t^*f)\,d\mu
 \le C_{d,\alpha}
 W_{1,\Psi_t}(f\mu,\mu),
\] where $$
 \Psi_t(x,y)
 =  \log\left(1+
 \chi^2(|x-y|,t)\right).
$$
\end{pro1}
\proof It is easy to see that there is a constant $c_0>0$ such that for all $r>0$,
$$\log(1+r^2)\ge c_0 \begin{cases} r^2,&\quad r\le 1,\\
\log(1+r),&\quad r\ge 1.\end{cases}$$ Then, the assertion is a consequence of the log-Harnack inequality established in Theorem \ref{main result}(1) and \cite[Theorem 1.4.2]{WangMonograph2013}.\qed

We further consider the ultracontractivity for the Markov semigroup $(P_t)_{t\ge0}$ associated with the SDE \eqref{SDE}. For this, we need the following lemma.

\begin{lem1}\label{thm:nonlinear-ode-estimate}
Let $C_1>0, \theta>0, C_2\in\mbb R$. Suppose that
$f\in C^1([0,\infty))$ satisfies $f(t)\ge0$ for all $t\ge0$ and
\begin{equation}\label{ineq equ}
f'(t)\le -C_1f(t)^{1+\theta}+C_2f(t),
\qquad t>0.
\end{equation}
Then for every $t>0$,
$$
f(t)\le
\begin{cases}
\displaystyle
\left[
\frac{C_1}{C_2}
\left(1-e^{-\theta C_2t}\right)
\right]^{-1/\theta},
& C_2\neq0,\\[2ex]
(\theta C_1t)^{-1/\theta},
& C_2=0.
\end{cases}
$$
\end{lem1}

\proof The proof is split into two steps.

{\it Step $1$.}\,\, By \eqref{ineq equ},
$$
f'(t)\le C_2f(t),\quad t>0,
$$ and so
$$
\frac{d}{dt}\left(e^{-C_2t}f(t)\right)\le0,
\quad t>0.
$$
If $f(t_0)=0$ for some $t_0\ge0$, then
$f(t)=0$ for all $t\ge t_0$.

{\it Step $2$.}\,\, Suppose that $f(0)=0$. Then the desired assertion follows from the result in Step 1. Next, we consider the case that $f(0)>0$.

Fix $t>0$. If $f(t)=0$, the conclusion is trivial. If $f(t)>0$, by the conclusion in Step 1, we know that $f(s)>0$ for every $s\in[0,t]$. Set
$$
v(s)=f(s)^{-\theta},\quad s\in[0,t].
$$
According to \eqref{ineq equ},
$$
v'(s)+\theta C_2v(s)\ge \theta C_1,\quad s\in[0,t].
$$
This is,
\begin{equation}\label{diff ineq}
\frac{d}{ds}\left(e^{\theta C_2s}v(s)\right)
\ge \theta C_1e^{\theta C_2s},\quad s\in[0,t].
\end{equation}
If $C_2\neq0$, integrating the inequality above over $[0,t]$ gives us
$$
v(t)\ge
e^{-\theta C_2t}v(0)
+\frac{C_1}{C_2}\left(1-e^{-\theta C_2t}\right)
\ge
\frac{C_1}{C_2}\left(1-e^{-\theta C_2t}\right),
$$
which implies that
$$
f(t)=v(t)^{-1/\theta}
\le
\left[
\frac{C_1}{C_2}
\left(1-e^{-\theta C_2t}\right)
\right]^{-1/\theta}.
$$
If $C_2=0$, by \eqref{diff ineq}, we have
$$
v(t)\ge v(0)+\theta C_1t\ge\theta C_1t,
$$
and so
$$
f(t)\le(\theta C_1t)^{-1/\theta}.
$$
Therefore, the proof is complete. \qed

\begin{pro1}\label{prop:ultracontractivity-superlinear}
Suppose that there are constants $c,\,\varepsilon>0$ and $\kappa\in\mbb R$ such that for all $x,y\in \R^d$,
\begin{equation}\label{ass:superlinear-difference}
\langle b(x)-b(y),x-y\rangle
\le
-c|x-y|^{2+\varepsilon}
+\kappa |x-y|^2.
\end{equation}
Then, there exists a unique invariant probability measure $\mu$ of $(P_t)_{t\ge0}$ such that $(P_t)_{t\ge0}$ is ultracontractive in $L^2(\mu)$ in the sense that for every $t>0$, $\|P_t\|_{L^2(\mu)\to L^\infty(\mu)}<\infty.$
\end{pro1}

\proof
In the case of \eqref{ass:superlinear-difference}, the drift $b(x)$ satisfies the dissipative property for large distances, the assertion for the existence and the uniqueness of an invariant probability measure $\mu$ can be verified by applying the refined basic coupling; e.g.\ see \cite[Section 1.1]{LuoWang2019} for the details.

Let $(X^x_t)_{t\ge0}$ and $(Y^y_t)_{t\ge0}$ be two strong solutions to the SDE \eqref{SDE} starting from $x$ and $y$, respectively. Then, according to \eqref{ass:superlinear-difference},
\beqnn
\frac{d}{dt}|Y_t^y-X^x_t|^2=
2\langle b(Y_t^y)-b(X_t^x),Y_t^y-X_t^x\rangle
\le -2c|Y_t^y-X^x_t|^{2+\varepsilon}+2\kappa |Y_t^y-X^x_t|^2.
\eeqnn
Applying Lemma \ref{thm:nonlinear-ode-estimate} with $C_1=2c,C_2=2\kappa$ and $\theta=\varepsilon/2,$ we obtain that for
$x,y\in\mbb R^d$ and $t>0$,
\begin{equation}\label{differ of processes2}
|Y^y_t-X^x_t|\le \Lambda_{c,\kappa,\varepsilon,t}:=
\begin{cases}
\left[c
\left(1-e^{-\varepsilon\kappa t}\right)/\kappa\right]^{-1/\varepsilon},
& \kappa\neq0,\\[2ex]
\left(c\varepsilon t\right)^{-1/\varepsilon},
& \kappa=0.
\end{cases}
\end{equation}

According to Theorem \ref{main result}(2) with $p=2$, for every $u,v\in\mbb R^d$ and $t>0$,
\begin{equation}\label{example harnack-p2}
(P_tf(v))^2\le P_tf^2(u)\mathcal H_t(|u-v|),
\end{equation}
where
$$
\mathcal H_t(|u-v|):
=
\begin{cases}
 1+
C_{d,\alpha}
\chi^2(|u-v|,t),
&\quad
\chi(|u-v|,t)\le1,\cr
C_{d,\alpha}
(1+
\chi(|u-v|,t))^{d+\alpha},
&\quad
\chi(|u-v|,t)>1.
\end{cases}
$$
Fix $t>0$. By the Markov property, Jensen's inequality,
\eqref{differ of processes2} and \eqref{example harnack-p2}, we have
\beqnn
(P_tf(x))^2\ar\le\ar
\mbb E\left[(P_{t/2}f(X_{t/2}^x))^2\right]
\le \mbb E\left[P_{t/2}f^2(Y^y_{t/2})\right]\mathcal H_{t/2}\left(\left|Y^y_{t/2}
-X_{t/2}^x\right|\right)\cr
\ar\le\ar P_tf^2(y)\mathcal H_{t/2}(\Lambda_{c,\kappa,\varepsilon, t/2}),
\eeqnn
where the last inequality is due to the increasing property of $r\mapsto\chi(r,t)$ for any $t\ge0$. Then, integrating the inequality above with respect to $\mu(dy)$ gives us
$$
(P_tf(x))^2\le
\mathcal H_{t/2}(\Lambda_{c,\kappa,\varepsilon, t/2})\mu(f^2),
$$ where we also used the invariant property of $\mu$.
The right-hand side is independent of $x$, and the desired result follows. \qed

\ \

\noindent{{\bf Acknowledgement}}\,\, The research of Shukai Chen is supported by the National Natural Science Foundation of China (Nos. 12401167 and 12671178) and Fujian Provincial Natural Science Foundation of China
(No.\ 2024J08050). The research of Jian Wang is supported by the National Key R\&D Program of China (2022YFA1006003) and the National Natural Science Foundation  of China (Nos. 12225104 and 12531007).

\end{document}